\pdfoutput=1
\PassOptionsToPackage{hyphens}{url}   %
\documentclass[9pt,journal]{IEEEtran}
\input{glyphtounicode}\pdfgentounicode=1   %
\pdfglyphtounicode{summationtext}{2211}\pdfglyphtounicode{producttext}{220F}\pdfglyphtounicode{mapsto}{007C}
\pdfglyphtounicode{parenleftbig}{0028}\pdfglyphtounicode{parenrightbig}{0029}
\pdfglyphtounicode{bracketleftBig}{005B}\pdfglyphtounicode{bracketrightBig}{005D}
\usepackage[T1]{fontenc}
\usepackage[utf8]{inputenc}
\usepackage{amsmath,amssymb}
\usepackage{lmodern}               %
\usepackage{newtxtext}             %
\input{omllmm.fd}\input{omslmsy.fd}\input{ot1lmr.fd}
\DeclareFontShape{OML}{lmm}{m}{it}{<-7.5>lmmi10<7.5-8.5>lmmi8<8.5-9.5>lmmi9<9.5->lmmi10}{}
\DeclareFontShape{OML}{lmm}{b}{it}{<->lmmib10}{}
\DeclareFontShape{OML}{lmm}{bx}{it}{<->lmmib10}{}
\DeclareFontShape{OMS}{lmsy}{m}{n}{<-7.5>lmsy10<7.5-8.5>lmsy8<8.5-9.5>lmsy9<9.5->lmsy10}{}
\DeclareFontShape{OMS}{lmsy}{b}{n}{<->lmbsy10}{}
\DeclareFontShape{OT1}{lmr}{m}{n}{<-7.5>rm-lmr10<7.5-8.5>rm-lmr8<8.5-9.5>rm-lmr9<9.5->rm-lmr10}{}
\DeclareFontShape{OT1}{lmr}{bx}{n}{<-7.5>rm-lmbx10<7.5-8.5>rm-lmbx8<8.5-9.5>rm-lmbx9<9.5->rm-lmbx10}{}
\usepackage{bm}
\usepackage{graphicx}
\usepackage{adjustbox}             %
\usepackage{booktabs}
\usepackage{colortbl}              %
\usepackage{arydshln}              %
\usepackage{threeparttable}        %
\usepackage{xcolor}
\usepackage{soul}                  %
\usepackage{tikz}                  %
\usetikzlibrary{shapes.geometric,arrows.meta,positioning}
\ifdefined\RawParEnd\else\let\RawParEnd\endgraf\fi %
\sethlcolor{yellow}
\usepackage{enumitem}
\usepackage{needspace}
\usepackage[hidelinks,pdfauthor={Bin Liu},
  pdftitle={Minimum System Strength Assessment via Equivalent Machines at System Strength Nodes: Uniqueness and Conservatism}]{hyperref}
\usepackage[capitalise]{cleveref}
\crefname{figure}{Fig.}{Figs.}\Crefname{figure}{Fig.}{Figs.}   %
\crefformat{equation}{(#2#1#3)}\Crefformat{equation}{Equation~(#2#1#3)}
\crefname{appsec}{Appendix}{Appendices}\Crefname{appsec}{Appendix}{Appendices}   %
\usepackage{cite}
\usepackage{accsupp}               %

\makeatletter
\g@addto@macro\normalsize{%
  \abovedisplayskip 4pt plus 1pt minus 1pt\belowdisplayskip\abovedisplayskip
  \abovedisplayshortskip 0pt plus 1pt\belowdisplayshortskip 2pt plus 1pt minus 1pt}
\def\section{\@startsection{section}{1}{\z@}{1.0ex plus 0.6ex minus 0.3ex}%
  {0.4ex plus 0.3ex}{\normalfont\normalsize\centering\scshape}}
\def\subsection{\@startsection{subsection}{2}{\z@}{0.9ex plus 0.6ex minus 0.3ex}%
  {0.3ex plus 0.2ex}{\normalfont\normalsize\itshape}}
\makeatother

\newcommand{\SI}[2]{\text{#1\,#2}}  %
\newcommand{\acttext}[2]{\BeginAccSupp{method=hex,unicode,ActualText=#1}#2\EndAccSupp{}}
\newcommand{\Flow}{\mathord{\acttext{00460332}{\underline{F}}}}
\newcommand{\Slow}{\mathord{\acttext{00530332}{\underline{\bm{S}}}}}
\newcommand{\RuleE}{\mathcal{E}}   %
\newcommand{\RuleM}{\mathcal{M}}   %
\newcommand{\RuleMC}{\mathcal{M}\text{-}\mathcal{C}}   %
\newcommand{\mapsTo}{\mathrel{\acttext{21A6}{\mapsto}}}
\newcommand{\proposition}[1]{\par\textbf{#1}\ }  %
\makeatletter
\let\IEEEorig@makecaption\@makecaption
\long\def\@makecaption#1#2{%
  \ifx\@captype\@IEEEtablestring
    \footnotesize\bgroup\par\centering\@IEEEtabletopskipstrut{\normalfont\footnotesize #1:} {\normalfont\footnotesize\scshape #2}\par\addvspace{0.5\baselineskip}\egroup
    \@IEEEtablecaptionsepspace
  \else \IEEEorig@makecaption{#1}{#2}\fi}
\makeatother
\graphicspath{{figures/}}
\setlist{nosep}
\setlist{leftmargin=*}

\newcommand{\IeeeTwoNegSsn}{21}
\newcommand{\IeeeTwoNegEq}{$-$115}

\newcommand{\PjmTwoEqC}{$-$54}
\newcommand{\PjmTwoEqD}{1,170}
\newcommand{\PjmTwoOptD}{1,137}
\newcommand{\PjmTwoFcOpt}{2,432}

\newcommand{\PjmZeroRhoMin}{1.02}

\newcommand{\PjmZeroRhoMed}{1.02}

\newcommand{\PjmZeroRatioMax}{2.45}

\newcommand{\PjmZeroFamMax}{1.49}

\newcommand{\PjmZeroFmTotal}{2,616}

\newcommand{\PjmZeroMarginMed}{24.5}

\newcommand{\PjmOneRhoMin}{1.21}

\newcommand{\PjmOneRhoMed}{1.24}

\newcommand{\PjmOneRatioMax}{2.52}
\newcommand{\PjmOneFamMin}{1.00}
\newcommand{\PjmOneFamMax}{1.28}

\newcommand{\PjmOneFmTotal}{1,536}
\newcommand{\PjmOneMustMva}{1,250}
\newcommand{\PjmOneMarginMed}{41.0}

\newcommand{\PjmTwoRhoMin}{1.02}

\newcommand{\PjmTwoRhoMed}{1.02}

\newcommand{\PjmTwoRatioMax}{1.53}

\newcommand{\PjmTwoFmTotal}{1,137}
\newcommand{\PjmTwoMustMva}{1,500}
\newcommand{\PjmTwoMarginMed}{17.5}

\newcommand{\IeeeZeroNOneSsnMin}{0.51}

\newcommand{\IeeeZeroRhoMin}{1.23}
\newcommand{\IeeeZeroRhoMax}{4.25}

\newcommand{\IeeeZeroRhoMed}{1.94}

\newcommand{\IeeeZeroFamMin}{1.08}

\newcommand{\IeeeZeroNComb}{59,049}
\newcommand{\IeeeZeroNFeas}{5,290}
\newcommand{\IeeeZeroNMin}{165}

\newcommand{\IeeeZeroFmTotal}{1,402}

\newcommand{\IeeeZeroBestWorstMax}{5.94}
\newcommand{\IeeeZeroBestWorstMed}{1.24}
\newcommand{\IeeeZeroBestWorstMaxBus}{10}

\newcommand{\IeeeZeroRuntime}{41}

\newcommand{\IeeeOneRhoMin}{1.01}

\newcommand{\IeeeOneRhoMed}{1.21}

\newcommand{\IeeeOneFamMin}{1.00}

\newcommand{\IeeeOneFmTotal}{478}
\newcommand{\IeeeOneMustMva}{6,070}

\newcommand{\IeeeOneBestWorstMed}{1.14}

\newcommand{\IeeeTwoRhoMin}{1.01}

\newcommand{\IeeeTwoRhoMed}{1.11}

\newcommand{\IeeeTwoFmTotal}{198}
\newcommand{\IeeeTwoMustMva}{7,270}

\newcommand{\IeeeTwoBestWorstMed}{1.20}

\newcommand{\NOneSsnEmHigher}{15}
\newcommand{\NOneSsnCases}{21}

\newcommand{\RobTotal}{38}
\newcommand{\PjmRobR}{2,350}
\newcommand{\RhoMinAll}{1.000001}
\newcommand{\RobOptTotal}{0}

\newcommand{\IeeeNNon}{113}
\newcommand{\EqSpreadMax}{$10^{-11}$}
\newcommand{\IeeeSensRssnMax}{3.0}
\newcommand{\IeeeSensRnonMax}{4.2}
\newcommand{\PjmSensRssnMax}{0.2}
\newcommand{\PjmSensRnonMax}{0.3}
\newcommand{\PjmNBus}{5}
\newcommand{\PjmNLine}{6}
\newcommand{\PjmRlist}{2,400, 2,300}

\newcommand{\IeeeNBus}{118}
\newcommand{\IeeeNLine}{186}
\newcommand{\IeeeRlist}{610, 610, 710, 630, 500}

\newcommand{\FamNear}{10}
\newcommand{\FamSamples}{2,000}

\newcommand{\RefMva}{14,745}

\newcommand{\AppTotalN}{478}
\newcommand{\AppTotal}{830}
\newcommand{\AppTotalPct}{73}

\newcommand{\AppNCont}{180}
\newcommand{\AppPairs}{900}
\newcommand{\AppViolN}{861}
\newcommand{\AppNFeasN}{3,576}
\newcommand{\AppNFeas}{1,633}

\newcommand{\AppRhoMin}{1.01}
\newcommand{\AppSsnMin}{0.88}
\newcommand{\AppSsnMax}{0.92}
\newcommand{\AppNOneRhoMin}{0.77}
\newcommand{\AppNOneBelow}{8}
\newcommand{\AppNOneSsnMin}{0.58}

\title{\fontsize{19.8}{24}\selectfont Minimum System Strength Assessment via Equivalent Machines\\ at System Strength Nodes: Uniqueness and Conservatism}
\author{Bin~Liu,~\IEEEmembership{Senior~Member,~IEEE}%
  \thanks{Bin Liu, a Chartered Professional Engineer (CPEng) with Engineers Australia, is based in Sydney, NSW 2000, Australia \mbox{(e-mail:} \mbox{eeliubin@ieee.org}). This paper represents the views of the author only.}%
  \thanks{During the preparation of this manuscript, the author utilised Claude Code (Anthropic) solely as a drafting and coding aid. The conceptualisation, methodology, analysis, and conclusions of this work are entirely those of the author, who critically reviewed, verified, and edited all content and assumes full responsibility for the final publication.}}

\IEEEaftertitletext{\vspace{-1.6\baselineskip}}   %
\begin{document}
\maketitle

\begin{abstract}
Minimum system strength ensures the secure and reliable operation of a power system and can be specified as a minimum three-phase fault level at carefully selected buses, namely the system strength nodes (SSNs). As such a requirement can be met by many portfolios of dispatching eligible system strength resources (SSRs) such as synchronous machines or grid-forming inverters when they become technically mature, an alternative and practical approach is modelling an equivalent machine (EM) at each of the SSNs, plus must-run SSRs, for assessment purposes. This paper explores such an approach and shows that the EM approach has a unique solution under mild conditions and, under system-normal conditions, is unlikely to overstate the system strength at non-SSN buses compared to the case when system strength is provided by real physical SSRs. This is proven for one SSN without must-run SSRs and supported by case studies on synthetic PJM-5 and IEEE-118 systems. Under $N{-}1$ conditions, the EM approach may be optimistic at some buses, in particular at the SSNs. 
The conservatism provides a security buffer for new connections to hedge future uncertainties on network development and SSR retirement, although the buffer becomes smaller with more must-run SSRs, as shown by the studies on the IEEE-118 system.
With requirements at the SSNs only for future development, the findings also imply that non-SSN buses may be left weaker if new SSRs are placed at the SSNs only, for example by a least-cost plan. This may require a comprehensive assessment of the whole power system, including non-SSN buses, for each of the candidate solutions. 
\end{abstract}


\section{Introduction}\label{sec:intro}

\IEEEPARstart{I}{n} some power systems, such as the National Electricity Market (NEM) in Australia, minimum system strength is planned by requiring minimum three-phase fault levels at selected nodes, namely the system strength nodes (SSNs), while considering various technical requirements, such as power system stability, voltage step limits and protection performance. In the NEM, the system operator declares such SSNs and sets the minimum requirement for each of the SSNs~\cite{aemc2021rule,aemo2022ssrm}. With such requirements, a system strength service provider (SSSP), usually the transmission network service provider (TNSP), is responsible for making that fault level available~\cite{aemo2022ssrm}. %

The requirement can be met in many ways. Any commitment of eligible system strength resources (SSRs), such as synchronous generators, synchronous condensers and grid-forming inverters when they become technically mature, that can lift every SSN to its minimum is compliant. However, whether an SSR is online depends on both the market operation and whether an obligation is in place, so a study that must hold for every compliant dispatch faces a combinatorial set of cases. To avoid this enumeration, an alternative and practical approach is to replace the physical SSRs by an \emph{equivalent machine} (EM) at each SSN, together with the must-run SSRs, and size the EMs so that the SSN fault levels meet the requirements under system-normal (intact network) conditions. The resulting minimum system strength case may then be used in downstream studies, in the expectation that it is conservative. During the energy transition, the retirement of synchronous generators, the uptake of new SSRs and network development are all uncertain, and such conservatism may give a security buffer against these uncertainties. The methodology in~\cite{aemo2022ssrm} also uses a related construct, an ``ideal fault level source'' at the SSN, to judge which buses are electrically close to it.

This paper explores whether replacing the physical SSRs by EMs in this way is an acceptable conservative alternative to enumerating dispatches, and how the replacement affects the assessment. Three questions are considered:
\begin{enumerate}[label=(Q\arabic*)]
  \item Is the EM sizing unique, and how should it be determined? %
  Two studies of the same system should give the same EMs, and the sizes should be realisable.
  \item Is the EM approach conservative at non-SSN buses under system-normal conditions and at all buses under $N{-}1$ conditions, and how do must-run SSRs affect this? All compliant dispatches meet the requirements at the SSNs by construction, but not necessarily once a branch or a must-run unit is lost, and they may differ widely at other buses. %
  \item What are the implications of such conservatism for both system strength assessment and planning? %
\end{enumerate}

Related work treats system strength at selected points as a constraint. Optimisation methods size and place synchronous condensers so that the system strength at connection points meets a threshold~\cite{hadavi2023planning}. These works do not examine how well a node-based EM representation reproduces the strength at the buses that are not constrained.

The paper examines (Q1)--(Q3) using the PJM 5-bus (PJM-5) and IEEE 118-bus (IEEE-118) synthetic test systems, with different SSN locations, must-run SSRs and generator locations. Within this scope, the main contributions are as follows.
\begin{itemize}
  \item It proves that, with each EM modelled as a synchronous machine, the EM sizes that meet the requirements exactly are unique under mild conditions, for any number of SSNs. As these sizes may be negative, a minimum-total sizing rule is also given (Q1).
  \item It proves, for one SSN without must-run SSRs, that the EM approach is conservative at every bus under system-normal conditions. The same held under system-normal conditions in all case studies, over various SSN locations and requirement levels, with and without must-run SSRs. The gap is smaller with more must-run SSRs, as tested in IEEE-118. With the EM sizes kept fixed, the EM approach may be optimistic under $N{-}1$ network conditions at some buses, in particular at the SSNs (Q2).
  \item It examines the security buffer at the non-SSN buses. As the EM approach is conservative, it may lead to stricter limits than needed, so an assessment based on real SSR portfolios may still be needed in some cases. The buffer is smaller under $N{-}1$ conditions. The buffer may also diminish if new SSRs are placed at the SSNs only, for example by a least-cost plan (Q3).
\end{itemize}

All findings apply strictly to these two synthetic test systems, PJM-5 and IEEE-118, under the idealised assumptions (A1)--(A5) of \cref{sec:fl}. The SSNs, requirement levels, must-run scenarios and synchronous fleets are assumed for the study, and the EMs are sized for system-normal conditions. The conservatism is tested under system-normal conditions and under $N{-}1$ conditions with the loss of one transmission line or transformer, or of one must-run unit. The propositions only apply in that idealised model. The paper does not evaluate any real power system, utility planning practice or regulatory methodology. A complex real-world power system would need detailed study before any of the findings is applied. The limitations of the investigations in this paper are further discussed in \cref{sec:limits}.

\Cref{sec:formulation} presents the models. \Cref{sec:case} describes the test systems and gives the sizing results and the tests of conservatism under system-normal and $N{-}1$ conditions, including the impact of the number of must-run SSRs. It also examines the implications of such conservatism for both system strength assessment and planning (\cref{sec:impact}). The paper is concluded in \Cref{sec:discussion}.

\Needspace{5\baselineskip}
\section{Models and Problem Formulation}\label{sec:formulation}

\subsection{Fault-level model and system strength requirement}\label{sec:fl}
System strength at a bus is measured by its three-phase fault level, as in node-based minimum fault level frameworks~\cite{aemo2022ssrm}. The calculation uses the classical short-circuit assumptions of the $Z$-bus method~\cite{grainger1994}:
\begin{enumerate}[label=(A\arabic*)]
  \item flat pre-fault voltage of \SI{1}{pu} and voltage factor $c=1$;
  \item loads, line charging and transformer taps neglected;
  \item network and source resistance neglected (the effect is quantified in \cref{sec:conservative}), and every branch reactance positive;
  \item each synchronous source is a \SI{1}{pu} voltage source behind its subtransient reactance;
  \item grid-following inverter-based resources (IBRs) do not contribute to the minimum fault level.
\end{enumerate}

Let $\mathcal{N}$ be the set of buses ($n=|\mathcal{N}|$) and $\bm{B}\in\mathbb{R}^{n\times n}$ the nodal susceptance matrix of the branches. $\bm{B}$ is a Laplacian matrix and therefore singular. A source with short-circuit power $S_i$ (MVA) at bus $i$ adds the shunt admittance $y_i = S_i/S_\mathrm{b}$ (pu) to the fault-reference node, where $S_\mathrm{b}=\SI{100}{MVA}$ is used in this paper. For a vector of source admittances $\bm{y}\ge\bm{0}$,
\begin{equation}
  \bm{Z}(\bm{y}) = \left(\bm{B} + \operatorname{diag}(\bm{y})\right)^{-1},\qquad
  F_m(\bm{y}) = S_\mathrm{b}/Z_{mm}(\bm{y}),
  \label{eq:fl}
\end{equation}
where $F_m$ is the fault level (MVA) at bus $m$ and $Z_{mm}$ the Th\'evenin reactance (pu). In a connected network, $\bm{Z}$ exists when at least one $y_i>0$. Since $\partial \bm{Z}/\partial y_i = -\bm{Z}\bm{e}_i\bm{e}_i^{\top}\bm{Z}$, where $\bm{e}_i$ is the $i$-th unit vector,
\begin{equation}
  \partial F_m/\partial y_i = S_\mathrm{b}\left(Z_{mi}/Z_{mm}\right)^{2} \ge 0,
  \label{eq:mono}
\end{equation}
so adding a synchronous source never lowers the fault level at any bus.

Let $\mathcal{K}\subset\mathcal{N}$ be the set of SSNs and $R_k$ (MVA) the minimum fault level required at SSN $k$, with $r_k=R_k/S_\mathrm{b}$ being its per unit value. A source configuration $\bm{y}$ is \emph{compliant} when
\begin{equation}
  F_k(\bm{y}) \ge R_k \qquad \forall k\in\mathcal{K}.
  \label{eq:req}
\end{equation}
The must-run SSRs give the admittance vector $\bm{y}^{\mathrm{mr}}$ and any shortfall is provided by physical SSRs in a real system, as in the case studies, or by fictitious SSRs in the EM approach.

\subsection{Equivalent machines: sizing rules, uniqueness and algorithms}\label{sec:fm}
An EM is a synchronous machine of adjustable short-circuit power $S_k$ placed at SSN $k$. It stands in for whatever combination of physical SSRs will provide system strength, and it is modelled exactly like them (A4): a \SI{1}{pu} voltage source behind the reactance $S_\mathrm{b}/S_k$, that is, the shunt admittance $S_k/S_\mathrm{b}$ at bus $k$. Its Norton form, a current $S_k/S_\mathrm{b}$ in parallel with the admittance $S_k/S_\mathrm{b}$, is the same circuit and gives the same fault levels. With the EMs connected,
\begin{equation}
  F^{\mathrm{EM}}_m(\bm{S}) = F_m\!\left(\bm{y}^{\mathrm{mr}} + \textstyle\sum_{k\in\mathcal{K}} \bm{e}_k S_k/S_\mathrm{b}\right),
  \label{eq:fm}
\end{equation}
which is nonlinear but monotone in $\bm{S}$ by \cref{eq:mono}. Two sizing rules are considered:
\begin{align}
  (\RuleE)\ \text{equality: } & F^{\mathrm{EM}}_k(\bm{S}) = R_k,\ k\in\mathcal{K}; \label{eq:eq}\\
  (\RuleM)\ \text{minimum total: } & \textstyle\min_{\bm{S}\ge\bm{0}}\ \sum_{k}S_k \nonumber\\[2pt]
  & \text{ s.t. } F^{\mathrm{EM}}_k(\bm{S})\ge R_k,\ k\in\mathcal{K}. \label{eq:min}
\end{align}
Rule $\RuleE$ has the same number of equations as unknown variables. Therefore, its solution can be found by solving a set of nonlinear equations. However, the solution may be negative, for example when must-run SSRs near SSN $k$ already exceed $R_k$. Rule $\RuleM$ is always realisable, since placing more-than-required EMs at the SSNs is always a feasible solution. However, as shown in the case studies later, the two rules give the same sizes in every scenario of the two test systems except S2 of both systems, where the solution of rule $\RuleE$ is negative at some SSNs. 

Let $\bm{Y}(\bm{S})=\bm{B}+\operatorname{diag}\big(\bm{y}^{\mathrm{mr}}+\sum_{k\in\mathcal{K}}\bm{e}_kS_k/S_\mathrm{b}\big)$ be the nodal admittance matrix of the short-circuit model with the EMs connected. With an \emph{island} defined as a part of the network connected by branches, we have the following proposition.

\proposition{Proposition 1 (uniqueness of rule $\RuleE$).} Let $\bm{S}^a$ and $\bm{S}^b$ solve \cref{eq:eq}, and let $\Omega$ be the closed box spanned by them, $\min(\bm{S}^a,\bm{S}^b)\le\bm{S}\le\max(\bm{S}^a,\bm{S}^b)$. If $\bm{Y}(\bm{S})$ is positive definite for every $\bm{S}\in\Omega$, then $\bm{S}^a=\bm{S}^b$. In particular:
\begin{enumerate}[label=(\alph*)]
  \item With a must-run SSR in every island, $\bm{Y}(\bm{S})$ is positive definite for all $\bm{S}\ge\bm{0}$, so rule $\RuleE$ has at most one non-negative solution.
  \item Without must-run SSRs, in a connected network, a solution with a positive EM at every SSN ($S_k>0$ for all $k$) is the only non-negative solution.
  \item With negative EM sizes, $\bm{Y}(\bm{S})$ is positive definite on the whole of $\Omega$ if it is positive definite at its lowest corner $\Slow=\min(\bm{S}^a,\bm{S}^b)$. Two solutions, including ones with negative sizes, are therefore equal whenever this check passes.
\end{enumerate}

\emph{Proof.} Write $\bm{s}=\bm{S}_\mathcal{K}/S_\mathrm{b}$. By \cref{eq:mono}, the Jacobian of $\bm{s}\mapsTo\bm{F}^{\mathrm{EM}}_\mathcal{K}/S_\mathrm{b}$ is
\begin{equation}
  \bm{\mathcal{J}} = \bm{D}^{-2}\left(\bm{Z}_{\mathcal{K}\mathcal{K}}\circ\bm{Z}_{\mathcal{K}\mathcal{K}}\right),\qquad \bm{D}=\operatorname{diag}(Z_{kk}),
  \label{eq:jac}
\end{equation}
where $\circ$ is the element-wise product. In $\Omega$, $\bm{Y}$ is symmetric positive definite, so $\bm{Z}=\bm{Y}^{-1}$ and its principal submatrix $\bm{Z}_{\mathcal{K}\mathcal{K}}$ are as well. By the Schur product theorem~\cite{horn2013matrix}, $\bm{H}=\bm{Z}_{\mathcal{K}\mathcal{K}}\circ\bm{Z}_{\mathcal{K}\mathcal{K}}$ is positive definite. For any index set $\mathcal{I}\subseteq\mathcal{K}$, the principal minor of $\bm{\mathcal{J}}$ is $\det(\bm{D}_\mathcal{I}^{-2})\det(\bm{H}_\mathcal{I})>0$, so $\bm{\mathcal{J}}$ is a P-matrix everywhere in $\Omega$. By the theorem of Gale and Nikaid\^{o}~\cite{gale1965jacobian}, a differentiable map whose Jacobian is a P-matrix everywhere on a box is one-to-one on it. Both solutions map to the same requirement vector, so $\bm{S}^a=\bm{S}^b$. \hfill$\square$

Both rules are nonlinear in $\bm{S}$, so they are solved iteratively. The two algorithms below rely on two facts.
\begin{enumerate}[label=(\roman*)]
  \item At every iteration, a solver needs the SSN fault levels for the current EM sizes and how fast each of them rises when an EM is enlarged. Both come from one short-circuit calculation for the current EM sizes, that is, from $\bm{Z}=(\bm{B}+\operatorname{diag}(\bm{y}))^{-1}$: $F^{\mathrm{EM}}_k=S_\mathrm{b}/Z_{kk}$ and, by \cref{eq:mono}, $\partial F^{\mathrm{EM}}_k/\partial S_i=(Z_{ki}/Z_{kk})^2$.
  \item An EM adds exactly its own size at its own SSN. $F^{\mathrm{EM}}_k=F^{(-k)}_k+S_k$, where $F^{(-k)}_k\ge0$ is the contribution of all other sources. For example, if the requirement is 1,000~MVA and the other sources give 700~MVA, an EM of 300~MVA meets it exactly. This fact gives rule $\RuleM$ a starting point that is always compliant (step 1 below).
\end{enumerate}
The two rules are then solved as follows.
\begin{itemize}
  \item Rule $\RuleE$ in \cref{eq:eq} is a square system of $|\mathcal{K}|$ equations. It is solved by the trust-region reflective least-squares method of SciPy~\cite{virtanen2020scipy} (\texttt{least\_squares}), which uses the fault levels and derivatives of fact (i) at every iteration. The sizes may be negative, also at an SSN without a must-run SSR, as long as $\bm{Y}(\bm{S})$ remains positive definite, which is checked at the solution. By Proposition~1, another solution can exist only if $\bm{Y}(\bm{S})$ loses positive definiteness between the two, and the solves from random starting points all reach the same sizes (\cref{sec:uniq}).
  \item Rule $\RuleM$ in \cref{eq:min} is solved in three steps.
  \begin{itemize}[labelwidth=1.3em,labelsep=0.4em,leftmargin=1.7em]
    \item[(1)] Start with every EM equal to the requirement of its own SSN, $S_k=R_k$. By fact (ii), $F^{\mathrm{EM}}_k=F^{(-k)}_k+R_k\ge R_k$ at every SSN, so this point is compliant whatever the other sources are.
    \item[(2)] From there, SciPy's SLSQP solver reduces the total EM size while keeping every SSN compliant, using fact (i) at every iteration.
    \item[(3)] The result is checked: it must meet the requirement at every SSN and satisfy the optimality (Karush--Kuhn--Tucker) conditions. Because \cref{eq:min} is convex (Appendix~\ref{app:convex}), a point that passes this check is the global minimum.
  \end{itemize}
\end{itemize}

\subsection{Compliant source configurations}\label{sec:disp}\label{sec:family}
\begin{figure}[t]
  \centering
  \includegraphics[trim=7 7 7 7,clip,width=1.00\linewidth]{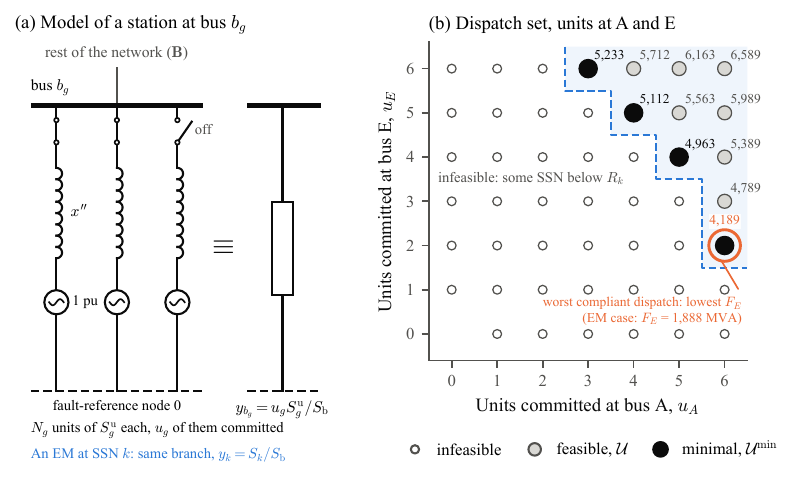}%
  \caption{Physical dispatch set. (a) Model of a station at bus $b_g$. The committed units act as one shunt admittance, and an EM is connected in the same way. (b) PJM-5 example without must-run SSRs, with up to six \SI{600}{MVA} units at each of buses A and E. Shaded: compliant set $\mathcal{U}$. Numbers: fault level (MVA) at bus E, lowest at the ringed dispatch.}
  \label{fig:dispatch}
\end{figure}

The EM case is compared with two sets of compliant configurations. The first is the \emph{physical dispatch set}. The physical fleet consists of stations $g$ at buses $b_g$, each with $N_g$ identical units of short-circuit power $S^{\mathrm{u}}_g$. A dispatch is the vector $\bm{u}$ of committed units, $u_g\in\{0,\dots,N_g\}$, beyond the must-run units, giving $\bm{y}(\bm{u})=\bm{y}^{\mathrm{mr}}+\sum_g \bm{e}_{b_g}u_g S^{\mathrm{u}}_g/S_\mathrm{b}$. The compliant set $\mathcal{U}$ contains every dispatch that meets \cref{eq:req}. The minimal set $\mathcal{U}^{\min}\subseteq\mathcal{U}$ contains the compliant dispatches in which de-committing any single unit breaks \cref{eq:req}. All dispatches are enumerated exhaustively. By \cref{eq:mono}, every compliant dispatch dominates a minimal one, so for every bus $m$
\begin{equation}
  \textstyle\Flow_m \equiv \min_{\bm{u}\in\mathcal{U}} F_m(\bm{u}) = \min_{\bm{u}\in\mathcal{U}^{\min}} F_m(\bm{u}),
  \label{eq:worst}
\end{equation}
which is the lowest fault level at bus $m$ that remains possible while every SSN is compliant. \Cref{fig:dispatch} shows how the units are modelled and illustrates the two sets on a small example.

\begin{figure}[t]
  \centering
  \includegraphics[trim=7 7 7 7,clip,width=1.00\linewidth]{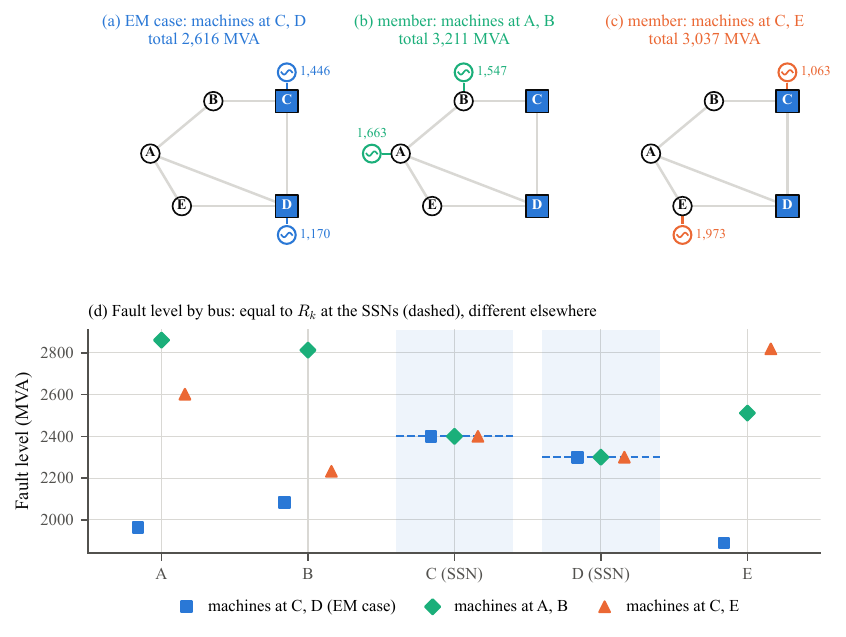}%
  \caption{Exact-equivalent family in PJM-5 without must-run SSRs. (a)--(c) Three members, each with machines (MVA) at two sites. Member (a) is the EM case. (d) Fault level at every bus.}
  \label{fig:family}
\end{figure}

The second is the \emph{exact-equivalent family}. Physical dispatches come in unit-sized steps, so they usually exceed $R_k$. The exact-equivalent family separates the effect of where strength is supplied from that of how much. For a set $\mathcal{G}$ of $|\mathcal{K}|$ candidate sites, physical SSRs are sized so that $F_k=R_k$ exactly at every SSN. The EM case is the member with $\mathcal{G}=\mathcal{K}$, where the SSNs are among the candidate sites. Every member is indistinguishable from the EM case when viewed only at the SSNs. \Cref{fig:family} illustrates three members in PJM-5.

\subsection{Conservatism of the EM approach}\label{sec:metrics}\label{sec:prop2}
For each non-SSN bus $m\in\mathcal{N}\setminus\mathcal{K}$, the EM fault level $F^{\mathrm{EM}}_m$ is the reference, and
\begin{equation}
  \rho_m = \Flow_m \,/\, F^{\mathrm{EM}}_m
  \label{eq:rho}
\end{equation}
is the \emph{conservatism ratio} of bus $m$. $\rho_m<1$ means that some compliant dispatch gives bus $m$ less strength than the EM case, so the EM case is \emph{optimistic} at that bus. $\rho_m\ge1$ means that it is \emph{conservative}, and $\rho_m-1$ measures how much strength it leaves out.

Downstream studies at non-SSN buses use quantities derived from the fault level, for example:
\begin{itemize}
  \item Switching a reactive bank of $Q$~MVAr at bus $m$ causes a voltage step of about $\Delta V_m = Q/F_m$ (pu)~\cite{aemo2022ssrm}. The largest bank that keeps the step within $\Delta V_{\max}$ is $Q^{\max}_m=\Delta V_{\max}F_m$.
  \item Protection at bus $m$ needs enough fault current to detect and clear a fault reliably, which requires a minimum fault level, $F_m\ge F^{\mathrm{prot}}_m$.
\end{itemize}
$\Delta V_m$ decreases and $Q^{\max}_m$ and the protection margin $F_m-F^{\mathrm{prot}}_m$ increase with $F_m$. Wherever $\rho_m\ge1$, the EM case therefore gives a conservative value of each, with a security buffer against future uncertainties, and a check passed in the EM case is passed by every compliant dispatch.

The following result shows why the EM approach is conservative in the simplest setting.

\proposition{Proposition 2 (single SSN).} Assume a connected network, a single SSN $k$ and no must-run SSRs. Then every compliant configuration $\bm{y}\ge\bm{0}$, with any number of machines at any buses, satisfies $F_m(\bm{y}) \ge F^{\mathrm{EM}}_m$ at every bus $m$. The proof is given in Appendix~\ref{app:prop2}.

Proposition~2 covers every compliant configuration, not only those that meet the requirement exactly. For several SSNs, or with must-run SSRs, the proof does not apply directly and further proof or investigation is needed. Those cases are tested numerically in \cref{sec:conservative}.

\Needspace{5\baselineskip}
\section{Case Studies}\label{sec:case}

\subsection{Case summary}\label{sec:proc}
\begin{figure}[t]
  \centering
  \includegraphics[trim=7 7 7 7,clip,width=0.62\linewidth]{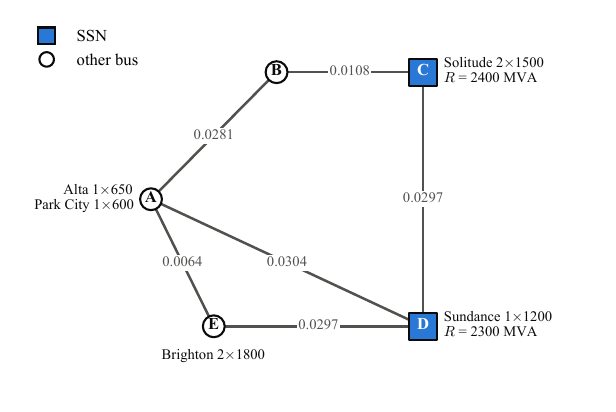}%
  \caption{PJM-5 network with branch reactances (pu on \SI{100}{MVA}), SSN requirements $R$ and stations (units $\times$ unit short-circuit power in MVA).}
  \label{fig:pjm5net}
\end{figure}

The PJM 5-bus system~\cite{li2010small} has \PjmNBus{} buses (A--E, \SI{230}{kV}) and \PjmNLine{} lines, with branch data used unchanged (\cref{fig:pjm5net}). Buses C and D are SSNs, with the system-normal requirements $(R_C,R_D)={}$\mbox{(\PjmRlist{})~MVA}. Both are electrically remote from bus A, with Alta and Park City. The physical fleet (Appendix~\ref{app:fleet}) is based on the original plants of the test system, with each unit's short-circuit power based on a subtransient reactance of about \SI{0.2}{pu} on its own rating, and with Solitude and Brighton split into two units each. In both test systems, the must-run SSRs are synchronous machines, called must-run machines below. Three must-run scenarios are studied: no must-run machine (\textbf{S0}), Alta and Park City must-run (\textbf{S1}, \PjmOneMustMva{}~MVA), and one Solitude unit must-run at SSN C (\textbf{S2}, \PjmTwoMustMva{}~MVA), a case in which the two sizing rules differ.

The IEEE 118-bus system~\cite{uwpstca} (\IeeeNBus{} buses, \IeeeNLine{} branches including transformers) is used with a modified generation mix. Ten synchronous stations of two identical units each are retained, and the other 44 generators are replaced by grid-following IBRs that are not credited. The five SSNs are weak \SI{138}{kV} buses 21, 43, 53, 72 and 107, in five different areas. Their requirements, $R={}$\IeeeRlist{}~MVA, are the fault levels of a \emph{reference dispatch}, which stands for the \emph{traditional fleet}.\footnote{Following the practice in~\cite{aemo2022ssrm}, the minimum fault levels are anchored to a credible minimum synchronous dispatch. Here the reference dispatch has one unit online at every station (\RefMva{}~MVA in total), and its fault level at each SSN is rounded down to \SI{10}{MVA}.} Three scenarios are studied: no must-run machine (\textbf{S0}), one must-run unit each at stations SG10, SG69 and SG89 (\textbf{S1}, \IeeeOneMustMva{}~MVA), and the units of S1 together with three must-run synchronous condensers (SCs) of 400~MVA at buses 22, 44 and 24, next to SSNs 21, 43 and 72 (\textbf{S2}, \IeeeTwoMustMva{}~MVA), a case in which the two sizing rules differ. The SCs are not part of the reference dispatch, so the requirements are the same in every scenario.

For every system and scenario, the EMs are sized with both rules (\cref{sec:fm}) and the exact-equivalent family is built (\cref{sec:disp}). The candidate sites for SSRs in the exact-equivalent family are every pair of buses in PJM-5 and \FamSamples{} random sets in IEEE-118, each with one machine near each SSN, taken from the \FamNear{} buses electrically closest to it (excluding SSNs). As a benchmark for the EM approach, every commitment of the physical fleet is also enumerated to identify the compliant dispatches and their fault levels at all buses. There are $\prod_g(N_g+1)$ commitments, which is $3^{10}={}$\IeeeZeroNComb{} in IEEE-118 (S0), a number that grows exponentially with the number of stations, whereas the EM approach needs only one EM case. The whole study of S0, including this enumeration, took \IeeeZeroRuntime{}~s on a desktop computer (Python with NumPy and SciPy).

The minimal dispatches are identified among the compliant ones. At each bus, the compliant fault levels then range from $\Flow_m$, which by \cref{eq:worst} is given by the minimal dispatches, to the dispatch with all units on. The conservatism ratio $\rho_m$ of \cref{sec:metrics} is evaluated for the compliant dispatches and, in the same way, for the members of the exact-equivalent family.

\subsection{Uniqueness and size of the EM solution}\label{sec:uniq}
\Cref{tab:fm} gives the EM sizes and the resulting SSN fault levels. For every scenario, rule $\RuleE$ solved from eight random starting points converged to the same sizes (largest spread \EqSpreadMax{}~MVA), consistent with Proposition~1. The two rules give the same sizes in every scenario except S2 of both systems. In PJM-5 S2, rule $\RuleE$ gives \PjmTwoEqC{}~MVA at C, because the must-run unit at C and the EM of \PjmTwoEqD{}~MVA at D would otherwise lift C above $R_C$. Rule $\RuleM$ sets the EM at C to zero and needs \PjmTwoOptD{}~MVA at D, which leaves $F_C={}$\PjmTwoFcOpt{}~MVA, above $R_C$. In IEEE-118 S2, likewise, the must-run machines, with the SCs, lift SSNs 21, 43 and 72 above their requirements. Rule $\RuleE$ then gives negative sizes at these SSNs, down to \IeeeTwoNegEq{}~MVA at SSN \IeeeTwoNegSsn{}, while rule $\RuleM$ sets them to zero and leaves their fault levels above the requirements.

Must-run machines reduce the EM capacity. In IEEE-118 the total EM size is \IeeeZeroFmTotal{}~MVA without must-run machines (S0), \IeeeOneFmTotal{}~MVA in S1 and \IeeeTwoFmTotal{}~MVA in S2. In PJM-5 it is \PjmZeroFmTotal{}~MVA in S0, \PjmOneFmTotal{}~MVA in S1 and \PjmTwoFmTotal{}~MVA in S2.

\begin{table}[t]
  \centering
  \caption{EM sizes (MVA), with $R_k$ and, where higher, $F^{\mathrm{EM}}_k$ in parentheses}
  \label{tab:fm}
  \linespread{1}\footnotesize\setlength{\tabcolsep}{3pt}
  \begin{adjustbox}{max width=\columnwidth}\begin{tabular}{@{}lrlrrrrrr@{}}
\toprule
Scen. & Must-run & Rule & Total & \multicolumn{5}{c}{EM size at each SSN (MVA)} \\
 & (MVA) & & (MVA) & & & & & \\
\midrule
\multicolumn{3}{@{}l}{\emph{PJM-5}} & & C (2,400) & D (2,300) &  &  &  \\
S0 & 0 & $\mathcal{E}$, $\mathcal{M}$ & 2,616 & 1,446 & 1,170 &  &  &  \\
\arrayrulecolor{black!20}\cmidrule[0.4pt]{1-9}\arrayrulecolor{black}
S1 & 1,250 & $\mathcal{E}$, $\mathcal{M}$ & 1,536 & 1,122 & 414 &  &  &  \\
\arrayrulecolor{black!20}\cmidrule[0.4pt]{1-9}\arrayrulecolor{black}
S2 & 1,500 & $\mathcal{E}$ & 1,116 & $-$54 & 1,170 &  &  &  \\
 & & $\mathcal{M}$ & 1,137 & 0 (2,432) & 1,137 &  &  &  \\
\midrule
\multicolumn{3}{@{}l}{\emph{IEEE-118}} & & 21 (610) & 43 (610) & 53 (710) & 72 (630) & 107 (500) \\
S0 & 0 & $\mathcal{E}$, $\mathcal{M}$ & 1,402 & 270 & 248 & 366 & 267 & 251 \\
\arrayrulecolor{black!20}\cmidrule[0.4pt]{1-9}\arrayrulecolor{black}
S1 & 6,070 & $\mathcal{E}$, $\mathcal{M}$ & 478 & 105 & 79 & 147 & 71 & 77 \\
\arrayrulecolor{black!20}\cmidrule[0.4pt]{1-9}\arrayrulecolor{black}
S2 & 7,270 & $\mathcal{E}$ & 54 & $-$115 & $-$17 & 124 & $-$13 & 75 \\
 & & $\mathcal{M}$ & 198 & 0 (726) & 0 (630) & 122 & 0 (647) & 75 \\
\bottomrule
\end{tabular}
\end{adjustbox}
\end{table}

\begin{table}[t]
  \centering
  \caption{Conservatism ratios at the non-SSN buses, system-normal}
  \label{tab:rel}
  \linespread{1}\scriptsize
  \begin{threeparttable}
  {\setlength{\tabcolsep}{2pt}
\begin{tabular}{@{}llrrr@{\hspace{6pt}}rrr@{\hspace{6pt}}r@{\hspace{6pt}}rrr@{}}
\toprule
 & & \multicolumn{6}{c}{Physical dispatches} & \multicolumn{4}{c}{Exact-equivalent family} \\
\cmidrule(lr){3-8}\cmidrule(l){9-12}
 & & \multicolumn{3}{c}{Number} & \multicolumn{3}{c}{$\rho_m$} & \multicolumn{1}{c}{Number} & \multicolumn{3}{c}{$\rho^{\mathrm{fam}}_m$} \\
\cmidrule(lr){3-5}\cmidrule(lr){6-8}\cmidrule(lr){9-9}\cmidrule(l){10-12}
System & Scen. & All & CD & MD & Min & Med. & Max & & Min & Med. & Max \\
\midrule
PJM-5 & S0 & 72 & 47 & 5 & 1.02 & 1.02 & 1.03 & 6 & 1.00 & 1.00 & 1.00 \\
\arrayrulecolor{black!20}\cmidrule[0.4pt]{2-12}\arrayrulecolor{black}
 & S1 & 18 & 12 & 4 & 1.21 & 1.24 & 1.29 & 6 & 1.00 & 1.00 & 1.00 \\
\arrayrulecolor{black!20}\cmidrule[0.4pt]{2-12}\arrayrulecolor{black}
 & S2 & 48 & 43 & 4 & 1.02 & 1.02 & 1.02 & 0 & -- & -- & -- \\
\midrule
IEEE-118 & S0 & 59,049 & 5,290 & 165 & 1.23 & 1.94 & 4.25 & 599 & 1.08 & 1.32 & 1.72 \\
\arrayrulecolor{black!20}\cmidrule[0.4pt]{2-12}\arrayrulecolor{black}
 & S1 & 17,496 & 3,576 & 34 & 1.01 & 1.21 & 2.17 & 691 & 1.00 & 1.05 & 1.17 \\
\arrayrulecolor{black!20}\cmidrule[0.4pt]{2-12}\arrayrulecolor{black}
 & S2 & 17,496 & 6,630 & 33 & 1.01 & 1.11 & 1.76 & 0 & -- & -- & -- \\
\bottomrule
\end{tabular}}

  \begin{tablenotes}[flushleft]\scriptsize
    \item \emph{Note:} Number: dispatches in total (All), compliant (CD) and minimal (MD) dispatches, and members of the exact-equivalent family. $\rho_m=\min_{\bm{u}\in\mathcal{U}}F_m(\bm{u})/F^{\mathrm{EM}}_m$ and $\rho^{\mathrm{fam}}_m=\min_{\mathcal{G}}F_m(\mathcal{G})/F^{\mathrm{EM}}_m$. Min, Med., Max: minimum, median and maximum over the non-SSN buses. --: no member.
  \end{tablenotes}
  \end{threeparttable}
\end{table}

\subsection{Conservatism away from the SSNs}\label{sec:conservative}
\begin{figure}[t]
  \centering
  \includegraphics[trim=7 7 7 7,clip,width=1.00\linewidth]{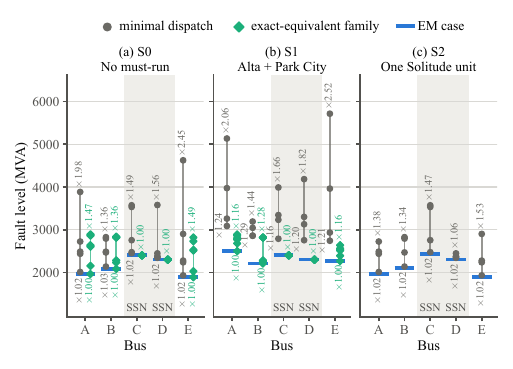}%
  \caption{PJM-5 fault levels by bus. Labels: highest and lowest value of each column as a multiple of the EM fault level. In S2, no exact-equivalent family member exists.}
  \label{fig:pjmcmp}
\end{figure}

\Cref{fig:pjmcmp} compares fault levels at all five buses of PJM-5. All cases meet the requirements at the SSNs C and D. At the non-SSN buses A, B and E, every minimal physical dispatch gives more than the EM case, from \PjmZeroRhoMin{} to \PjmZeroRatioMax{} times the EM fault level in S0, \PjmOneRhoMin{} to \PjmOneRatioMax{} in S1 and \PjmTwoRhoMin{} to \PjmTwoRatioMax{} in S2. Part of this excess is unit granularity, as the minimal dispatches exceed the SSN requirements by a median of \PjmZeroMarginMed{}\%, \PjmOneMarginMed{}\% and \PjmTwoMarginMed{}\%.

The exact-equivalent family meets $R_C$ and $R_D$ exactly, so it has no granularity excess. Its non-SSN fault levels are never below the EM fault level and reach \PjmZeroFamMax{} times it in S0 and \PjmOneFamMax{} in S1. Many system states thus look identical at the SSNs but differ elsewhere, and the gap is smaller with must-run machines. In S2, no member exists, but the must-run unit at SSN C also narrows the spread, as the highest ratio falls to \PjmTwoRatioMax{}, from \PjmZeroRatioMax{} in S0.

\Cref{tab:rel} gives the median $\rho_m$ over the non-SSN buses: \PjmZeroRhoMed{}, \PjmOneRhoMed{} and \PjmTwoRhoMed{} in S0, S1 and S2. It is highest in S1, where the granularity excess is largest, so $\rho_m$ may hide the smaller gap shown by the family. The lowest family ratio, \PjmOneFamMin{}, is given by the EM case itself, which is a member in PJM-5.

\begin{figure}[t]
  \centering
  \includegraphics[trim=7 7 7 7,clip,width=1.00\linewidth]{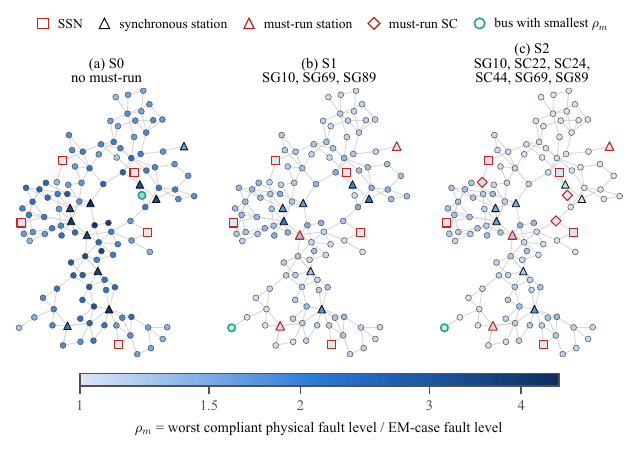}%
  \caption{IEEE-118: conservatism ratio $\rho_m$ at every bus. The smallest values at the non-SSN buses are \IeeeZeroRhoMin{} (S0), \IeeeOneRhoMin{} (S1) and \IeeeTwoRhoMin{} (S2).}
  \label{fig:map}
\end{figure}

\begin{figure}[t]
  \centering
  \includegraphics[trim=7 7 7 7,clip,width=1.00\linewidth]{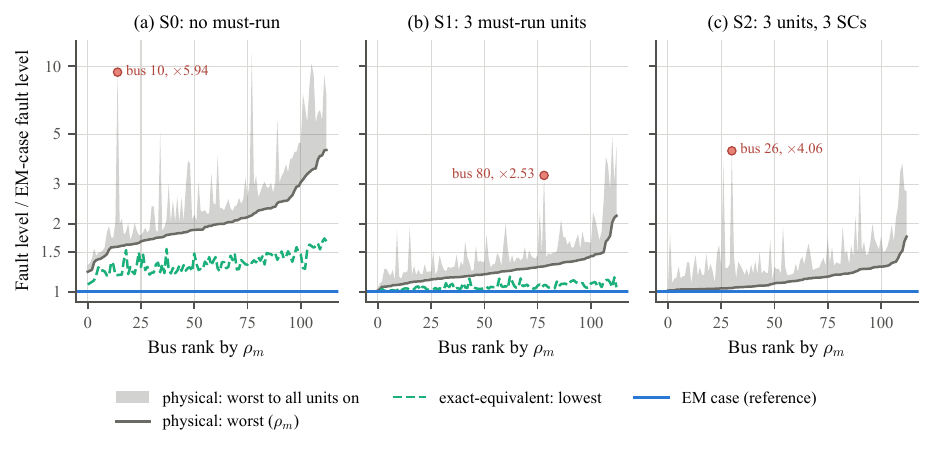}%
  \caption{IEEE-118: fault level at each non-SSN bus relative to the EM case (log scale), buses sorted by $\rho_m$.}
  \label{fig:ratio}
\end{figure}

For IEEE-118, \cref{tab:rel} also summarises the comparison, and \cref{fig:map,fig:ratio} show it bus by bus. The enumeration covered \IeeeZeroNComb{} commitments in S0, of which \IeeeZeroNFeas{} are compliant and \IeeeZeroNMin{} minimal.

The EM approach was not optimistic in any case tested. At every one of the \IeeeNNon{} non-SSN buses and in every scenario, the worst compliant dispatch gives at least the EM fault level: $\min_m\rho_m={}$\IeeeZeroRhoMin{}, \IeeeOneRhoMin{} and \IeeeTwoRhoMin{} for S0, S1 and S2. The exact-equivalent family, which has no granularity excess, shows the same ordering, with lowest ratios of \IeeeZeroFamMin{} (S0) and \IeeeOneFamMin{} (S1). The EM case is not a member here, as the candidate sites exclude the SSNs. In S2 of both systems, the family is empty, as the must-run machines already lift some SSNs above their requirements. This extends Proposition~2 empirically to five SSNs, with and without must-run machines.

In IEEE-118, the gap between the EM case and the compliant dispatches is smaller with more must-run machines, and the EM approach is most conservative, with the largest security buffer, when they are few. Without must-run machines (S0), the total EM size is \IeeeZeroFmTotal{}~MVA, against \RefMva{}~MVA for the reference dispatch. They sit where they are most effective for the SSNs, so the other buses receive less strength from them than from the physical SSRs. The median non-SSN bus has $\rho_m=\IeeeZeroRhoMed$, so even the worst compliant dispatch gives it almost twice the EM fault level. Most buses are well above the EM fault level, and the largest ratio is \IeeeZeroRhoMax{}. As must-run machines are added, the EM share falls and so does the gap. The median $\rho_m$ is \IeeeOneRhoMed{} in S1 and \IeeeTwoRhoMed{} in S2 (\cref{tab:rel,fig:ratio}).

The SSN requirement pins down the fault level only at the SSNs. Elsewhere, it may vary widely over the compliant dispatches (shaded in \cref{fig:ratio}). With all units on, the fault level at a non-SSN bus is a median of \IeeeZeroBestWorstMed{} (S0), \IeeeOneBestWorstMed{} (S1) and \IeeeTwoBestWorstMed{} (S2) times that of the worst compliant dispatch, and up to \IeeeZeroBestWorstMax{} times at bus \IeeeZeroBestWorstMaxBus{} in S0, marked in \cref{fig:ratio}(a).

The ordering could be an artefact of the chosen SSNs. The comparison was therefore repeated for every SSN pair in PJM-5, with both requirements set to the mean of the two study requirements (\PjmRobR{}~MVA), and for random five-bus SSN sets in IEEE-118, with requirements derived from the reference dispatch (\cref{tab:robust}). Across all \RobTotal{} SSN selections, the EM approach was optimistic at a bus in \RobOptTotal{} cases. The smallest ratio was \RhoMinAll{}, so the bound is tight: at some non-SSN bus, the worst compliant dispatch gives almost exactly the fault level of the EM case. The ordering of fault levels is thus proven for one SSN without must-run machines, and holds without exception in every other case tested under system-normal conditions.

\begin{table}[t]
  \centering
  \caption{Robustness to SSN selection}
  \label{tab:robust}
  \linespread{1}\footnotesize\setlength{\tabcolsep}{3pt}
  \begin{adjustbox}{max width=\columnwidth}\begin{tabular}{@{}lrrrr@{}}
\toprule
 & PJM-5 S0 & PJM-5 S1 & IEEE-118 S0 & IEEE-118 S1 \\
\midrule
SSN sets & 10 & 10 & 6 & 12 \\
$\min\rho$ over all sets & 1.01 & 1.02 & 1.00 & 1.00 \\
Sets where the EM case is optimistic & 0 & 0 & 0 & 0 \\
\bottomrule
\end{tabular}
\end{adjustbox}
\end{table}

Recomputing the fault levels of the EM case with complex impedances (branch resistance from the data, source $R/X=0.05$), with the EM sizes kept fixed, changed the SSN and non-SSN fault levels by at most \PjmSensRssnMax{}\% and \PjmSensRnonMax{}\% over all PJM-5 scenarios, and by at most \IeeeSensRssnMax{}\% and \IeeeSensRnonMax{}\% over all IEEE-118 scenarios. These changes are small compared with the dispatch-driven spread above, so the conclusions are not sensitive to (A3).

\subsection{\texorpdfstring{$N{-}1$}{N-1} check}\label{sec:n1}
All results above are for system-normal conditions. If downstream assessments are based on $N{-}1$ fault levels, the numbers may differ. Here, $N{-}1$ conditions cover the loss of one transmission line or transformer, or of one must-run unit.  An EM is connected at its SSN, whereas the physical SSRs it stands for may be some distance away, so the loss of a nearby branch may weaken the SSN much less in the EM case. Therefore, the EM approach may be less suited to $N{-}1$ conditions with a branch out.

The $N{-}1$ fault levels follow from the intact $\bm{Z}$ of \cref{eq:fl} without a new inversion. The loss of the branch between buses $i$ and $j$, with reactance $x_{ij}$, is a rank-one change of $\bm{B}$, so by the Sherman--Morrison formula\mbox{~\cite{sherman1950adjustment}}
\begin{equation}
  Z^{\prime}_{mm} = Z_{mm} + \frac{(Z_{mi}-Z_{mj})^2}{x_{ij}-Z_{ii}-Z_{jj}+2Z_{ij}}.
  \label{eq:n1}
\end{equation}
Branches whose loss splits the network (nine radial branches in IEEE-118) are left out. The loss of a must-run unit removes the same unit from the EM case and from every dispatch. The network then stays intact, so \cref{eq:n1} does not apply. Instead, the loss of a unit with short-circuit power $S_u$ at bus $i$ lowers $y_i$ in \cref{eq:fl} by $\Delta y=S_u/S_\mathrm{b}$, a rank-one change of $\operatorname{diag}(\bm{y})$, which gives $Z^{\prime}_{mm}=Z_{mm}+\Delta y\,Z_{mi}^2/(1-\Delta y\,Z_{ii})$.\footnote{Let $\bm{M}=\bm{B}+\operatorname{diag}(\bm{y})$ and $\bm{Z}=\bm{M}^{-1}$. The unit loss changes $\bm{M}$ to $\bm{M}-\Delta y\,\bm{e}_i\bm{e}_i^{\top}$, and the Sherman--Morrison formula gives
\[\bm{Z}^{\prime}=\bm{Z}+\frac{\Delta y\,\bm{Z}\bm{e}_i\bm{e}_i^{\top}\bm{Z}}{1-\Delta y\,Z_{ii}},\]
whose $(m,m)$ entry, with $\bm{Z}$ symmetric, gives the expression above. The denominator is positive while a source remains at another bus, as $\Delta y\,Z_{ii}\le y_iZ_{ii}<1$.} The fault levels, intact and with a branch out, were checked against the short-circuit module of pandapower~\cite{thurner2018pandapower}, with relative differences below $10^{-13}$. In a check on every such contingency, with the EM sizes and the dispatches kept as in system-normal conditions, the lowest $N{-}1$ fault level over the compliant dispatches fell below that of the EM case in \NOneSsnEmHigher{} of the \NOneSsnCases{} SSN cases (two SSNs in PJM-5 and five in IEEE-118, each in three scenarios), including all five SSNs of IEEE-118 S0 and S1, and at a few non-SSN buses. Neither ordering holds in general when the EMs are sized for system-normal conditions. For example, every compliant dispatch keeps SSN D of PJM-5 S1, both SSNs of PJM-5 S2 and SSNs 21, 43 and 72 of IEEE-118 S2 stronger than the EM case under $N{-}1$. The loss of a must-run unit is simpler than a branch outage, as it removes the same source from every case.

\proposition{Remark (unit loss, single SSN).} Assume a connected network and a single SSN $k$, with the EM sized for system-normal conditions by rule $\RuleE$ or $\RuleM$ and $S_k\ge0$. After the loss of the same must-run unit in both cases, every compliant configuration $\bm{y}$ still gives $F_k\ge F^{\mathrm{EM}}_k$ at the SSN. The proof is given in \cref{app:prop3}.

\begin{figure}[t]
  \centering
  \includegraphics[trim=7 7 7 7,clip,width=1.00\linewidth]{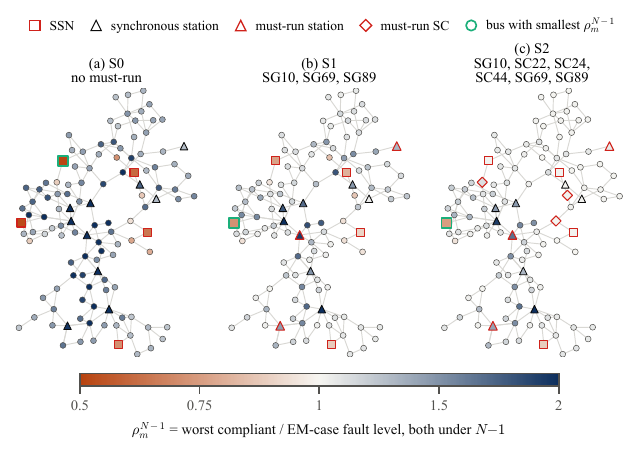}%
  \caption{IEEE-118: ratio $\rho^{N-1}_m$ of the worst $N{-}1$ fault level over the compliant dispatches to that of the EM case, at every bus including the SSNs. Values below 1 mean that the EM case overstates the $N{-}1$ fault level.}
  \label{fig:n1}
\end{figure}

In the test systems with several SSNs, every unit loss likewise left all compliant dispatches at or above the EM case at the SSNs, so the optimism there comes from branch outages. \Cref{tab:n1} gives the ratios under $N{-}1$ for both systems, each fault level being the lowest over these contingencies, and \cref{fig:n1} shows the ratio $\rho^{N-1}_m$ bus by bus, including the SSNs, where it is as low as \IeeeZeroNOneSsnMin{} (S0). Assessments of $N{-}1$ conditions may therefore need to use physical dispatches.

\begin{table}[t]
  \centering
  \caption{Conservatism ratios under $N{-}1$}
  \label{tab:n1}
  \linespread{1}\scriptsize
  \begin{adjustbox}{max width=\columnwidth}{\setlength{\tabcolsep}{4.5pt}
\begin{tabular}{@{}llrrr@{\hspace{10pt}}r@{\hspace{10pt}}c@{\hspace{10pt}}rrr@{}}
\toprule
 & & \multicolumn{4}{c}{Physical dispatches, non-SSN buses} & SSNs & \multicolumn{3}{c}{Family, non-SSN buses} \\
\cmidrule(lr){3-6}\cmidrule(lr){7-7}\cmidrule(l){8-10}
System & Scen. & Min & Med. & Max & Below 1 & Min--max & Min & Med. & Max \\
\midrule
PJM-5 & S0 & 0.98 & 1.01 & 1.02 & 1 & 0.71--0.76 & 0.93 & 0.94 & 1.00 \\
\arrayrulecolor{black!20}\cmidrule[0.4pt]{2-10}\arrayrulecolor{black}
 & S1 & 1.06 & 1.10 & 1.32 & 0 & 0.86--1.00 & 0.97 & 1.00 & 1.00 \\
\arrayrulecolor{black!20}\cmidrule[0.4pt]{2-10}\arrayrulecolor{black}
 & S2 & 1.04 & 1.05 & 1.05 & 0 & 1.04--1.06 & -- & -- & -- \\
\midrule
IEEE-118 & S0 & 0.72 & 1.47 & 3.90 & 7 & 0.51--0.72 & 0.66 & 1.17 & 1.55 \\
\arrayrulecolor{black!20}\cmidrule[0.4pt]{2-10}\arrayrulecolor{black}
 & S1 & 0.85 & 1.13 & 2.96 & 7 & 0.72--0.91 & 0.79 & 1.03 & 1.33 \\
\arrayrulecolor{black!20}\cmidrule[0.4pt]{2-10}\arrayrulecolor{black}
 & S2 & 0.95 & 1.08 & 2.26 & 1 & 0.75--1.02 & -- & -- & -- \\
\bottomrule
\end{tabular}}
\end{adjustbox}
\end{table}

\subsection{Implications for assessment and planning}\label{sec:impact}\label{sec:buffer}\label{sec:planning}
Under system-normal conditions in the test systems, the EM case gives every non-SSN bus a fault level no higher than any compliant dispatch (\cref{tab:rel}). A check on the minimum fault level, such as the voltage step or protection, that passes in the EM case then passes under every compliant dispatch. The margin $1-1/\rho_m$ is a security buffer against SSR retirement and network development, larger with fewer must-run machines. It may also lead to stricter limits than needed, as a bus may fail a check in the EM case but under no compliant dispatch. Under $N{-}1$, the buffer is smaller and negative at some buses. If limits on new connections are based on $N{-}1$ fault levels, the EM case may then allow more at these buses than a compliant dispatch can support. An assessment based on physical SSR portfolios may complement the EM approach when a bus fails a check, when the buffer would lead to stricter limits or investment, or when $N{-}1$ conditions are considered.

Meeting the SSN requirements thus ensures that every non-SSN bus has at least its fault level in the EM case, but this may not be enough for local needs. The compliant dispatches may also give the same bus quite different fault levels (\cref{fig:ratio}). Each bus may thus be checked first in the EM case and, if it fails, against the compliant dispatches. It may then need operational measures, a requirement of its own or local plant.

With SSN-only requirements, if the least-cost plan places new SSRs at the SSNs, as other sites may need more capacity to meet the same requirements, the planned system resembles the EM case. The non-SSN buses may then be left weaker than with the traditional fleet, and the buffer may vanish. Planning may therefore need an assessment of the whole system, including the non-SSN buses, for each candidate solution.

\Needspace{4\baselineskip}
\section{Conclusion}\label{sec:discussion}

\subsection{Main findings}\label{sec:conclusion}
\begin{table}[t]
  \centering
  \caption{Approaches against the lowest compliant fault level (benchmark)}
  \label{tab:summary}
  \linespread{1}\scriptsize\setlength{\tabcolsep}{3pt}
  \begin{threeparttable}
  \begin{tabular}{@{}>{\raggedright\arraybackslash}p{0.2\columnwidth}>{\raggedright\arraybackslash}p{0.09\columnwidth}>{\raggedright\arraybackslash}p{0.32\columnwidth}>{\raggedright\arraybackslash}p{0.32\columnwidth}@{}}
    \toprule
     & & \multicolumn{2}{c}{Lowest fault level given, against the benchmark} \\
    \cmidrule(l){3-4}
    Approach & Cases & System-normal & $N{-}1$ (worst contingency) \\
    \midrule
    \multicolumn{4}{@{}l}{\emph{Physical dispatches}} \\
    All compliant & All & Full range, the lowest is the benchmark & Full range, the lowest is the benchmark \\
    \arrayrulecolor{black!20}\cmidrule[0.4pt]{1-4}\arrayrulecolor{black}
    Minimal & Few & Same lowest value as all compliant dispatches & Same lowest value as all compliant dispatches \\
    \arrayrulecolor{black!20}\cmidrule[0.4pt]{1-4}\arrayrulecolor{black}
    Reference & One & At or above the benchmark & At or above the benchmark \\
    \midrule
    \multicolumn{4}{@{}l}{\emph{Equivalent sources}} \\
    EM case, sized for $N$ & One & At least $R_k$ at the SSNs, at or below the benchmark elsewhere (conservative) & Above the benchmark at most SSNs and a few other buses (optimistic), at or below it elsewhere \\
    \arrayrulecolor{black!20}\cmidrule[0.4pt]{1-4}\arrayrulecolor{black}
    Exact-equivalent family & Many & $R_k$ at the SSNs, at or above the EM case elsewhere & Below the EM case at some buses \\
    \bottomrule
  \end{tabular}
  \begin{tablenotes}[flushleft]\scriptsize
    \item Benchmark: $\Flow_m$, the lowest fault level at bus $m$ over the compliant dispatches. $N{-}1$: each fault level is the lowest over the loss of one non-radial branch or one must-run unit, with the EM sizes and the compliant dispatches kept, and the benchmark is the lowest such level. Results for the test systems.
  \end{tablenotes}
  \end{threeparttable}
\end{table}
This paper explored whether replacing the physical SSRs by equivalent machines (EMs) at system strength nodes (SSNs) is an acceptable conservative alternative to enumerating compliant dispatches, and how the replacement affects the assessment. \Cref{tab:summary} compares the approaches considered and how they are likely to represent the minimum fault levels. Tests on the synthetic PJM 5-bus and IEEE 118-bus systems, under idealised assumptions and with zero to six must-run machines and different SSN and generator locations, under system-normal and $N{-}1$ conditions, suggest the following:
\begin{itemize}
  \item With each EM modelled as a synchronous machine, the EM sizes that meet the requirements exactly are unique under mild conditions, for any number of SSNs. As they may be negative when must-run machines are strong near an SSN, the minimum-total rule, which is always realisable, may be the more practical choice.
  \item Under system-normal conditions, no compliant configuration gave a lower fault level than the EM case at any bus, in every scenario and SSN selection tested. This is proven for one SSN without must-run machines, and the gap is smaller with more must-run machines. The EM approach may therefore serve in place of the enumeration for checks on the minimum fault level at non-SSN buses, such as voltage step and protection. It does not inform maximum fault levels.
  \item Under $N{-}1$ conditions, the EM case may be optimistic at some buses, in particular at the SSNs, where this came from branch outages. An $N{-}1$ assessment may therefore complement the EM case where post-contingency strength matters.
  \item The conservatism gives a security buffer for new connections against SSR retirement and network development, largest when must-run machines are few. It may also lead to stricter limits than needed, so an assessment based on physical SSR portfolios may complement the EM approach before such limits are imposed. If the limits are based on $N{-}1$ fault levels, the buffer is smaller and negative at some buses, so the EM case may then allow more at these buses than a compliant dispatch can support.
  \item The buffer may diminish if new SSRs are placed at the SSNs only, for example by least-cost planning, because the planned system then resembles the EM case. An assessment of the whole system, including the non-SSN buses, may therefore be needed for each candidate solution.
\end{itemize}
These suggestions are exploratory and not established rules. A complex real-world power system would need to be studied in detail before any of them is applied.

\subsection{Limitations and future work}\label{sec:limits}
The analysis uses the classical static short-circuit assumptions (A1)--(A5). Grid-following and grid-forming IBRs are not modelled in the case studies, but the approach would be the same once their fault-current contributions are represented. The EMs are sized for system-normal conditions, and the $N{-}1$ tests cover the loss of one transmission line or transformer, without radial branches, or of one must-run unit. Multiple contingencies and planned outages are not considered. All unit commitments are treated as credible, regardless of market or unit-commitment constraints, which widens the range of dispatches. The SSNs, the requirement levels, the physical fleets and the reference dispatch are assumptions of this paper, not data from a real system. The findings therefore apply strictly to the two synthetic test systems (PJM-5 and IEEE-118) under these idealised assumptions and do not evaluate any real power system, utility planning practice or regulatory methodology. The least-cost case in \cref{sec:planning} is a conditional remark, not tested by a planning study. It compares installed capacity only, and thus assumes the same unit cost at every site and gives no value to strength at other buses. Finally, the ordering of fault levels is proven only for one SSN without must-run machines. The other cases rest on numerical evidence.

The EMs may also be sized for $N{-}1$ requirements. Preliminary numbers in \cref{app:n1sizing} suggest that such EMs may remain conservative at the non-SSN buses under system-normal conditions but may be optimistic under $N{-}1$, in particular at the SSNs. Extending the analysis to other systems and scenarios, multiple and planned outages, grid-forming IBRs and strength metrics based on electromagnetic transient simulation would be a natural next step. The selection of SSNs that are both effective and efficient also merits investigation. An effective set is one whose requirements, once met, also give adequate strength at the other buses, and an efficient set achieves this with few nodes and without over-provision.

\section*{Appendix}
\setcounter{subsection}{0}\renewcommand{\thesubsection}{\Alph{subsection}}\renewcommand{\theHsubsection}{app.\Alph{subsection}}   %
\subsection{Convexity of rule \texorpdfstring{$\RuleM$}{M}}\label[appsec]{app:convex}
\Cref{eq:min} is a convex problem, although $F^{\mathrm{EM}}_k$ is nonlinear in $\bm{S}$. Write $s_i=S_i/S_\mathrm{b}$ and $p_i=Z_{ki}/Z_{kk}$, the voltage at bus $i$ when bus $k$ is held at \SI{1}{pu} by injecting a current into it, with the internal voltage of every source set to zero so that each source remains as its reactance to ground. By \cref{eq:mono}, a small increase of the EM at bus $i$ raises the fault level at SSN $k$ at the rate $p_i^2$. Differentiating once more gives the Hessian
\begin{equation}
  \frac{\partial^2 (F^{\mathrm{EM}}_k/S_\mathrm{b})}{\partial s_i\,\partial s_j}=-2p_ip_jZ^{(k)}_{ij},\quad
  Z^{(k)}_{ij}=Z_{ij}-Z_{ik}Z_{kj}/Z_{kk},
  \label{eq:hess}
\end{equation}
where $\bm{Z}^{(k)}$ is the reactance matrix of the same network with bus $k$ short-circuited to the reference node. It is the reactance matrix of a passive network, so it is positive semidefinite, and the Hessian is negative semidefinite. Each $F^{\mathrm{EM}}_k$ is therefore concave in $\bm{S}$, with diminishing returns: every additional MVA of EM raises the fault level at SSN $k$ by no more than the previous one. Each constraint $F^{\mathrm{EM}}_k\ge R_k$ then defines a convex set, and the objective is linear. Any local optimum is therefore global. Equivalently, $Z_{kk}\le1/r_k$ is the linear matrix inequality $\left[\begin{smallmatrix}\bm{B}+\operatorname{diag}(\bm{y})&\bm{e}_k\\ \bm{e}_k^{\top}&1/r_k\end{smallmatrix}\right]\succeq0$, so rule $\RuleM$ could also be solved as a semidefinite program~\cite{boyd2004convex}.

\subsection{Proof of Proposition 2}\label[appsec]{app:prop2}
Let $d(a,b)=(\bm{e}_a-\bm{e}_b)^{\top}\bm{B}^{+}(\bm{e}_a-\bm{e}_b)$ denote the effective reactance between buses $a$ and $b$ of the branch network, where $\bm{B}^{+}$ is the Moore--Penrose pseudoinverse of $\bm{B}$.

\begin{figure}[!htb]
  \centering
  \includegraphics[trim=7 7 7 7,clip,width=1.00\linewidth]{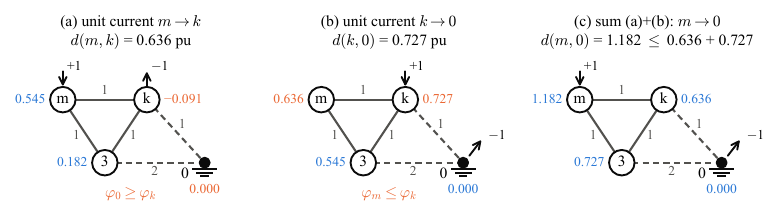}%
  \caption{Triangle inequality on a small augmented network, for a unit current (a) from $m$ to $k$, (b) from $k$ to 0, and (c) from $m$ to 0, the sum of (a) and (b). Numbers: node voltages and branch reactances (pu). Dashed: source branches to node 0.}
  \label{fig:triangle}
\end{figure}

\emph{Proof.} Add the fault-reference node $0$ to the network and treat each source as a branch of reactance $1/y_i$ between bus $i$ and node $0$. Then $Z_{mm}(\bm{y})=d_{\bm{y}}(m,0)$, the effective reactance between $m$ and $0$ in this augmented network. The triangle inequality\footnote{Let $\bm{\varphi}^1$ and $\bm{\varphi}^2$ be the bus voltages for a unit current from $m$ to $k$ and from $k$ to $0$ (\cref{fig:triangle}). Their sum carries a unit current from $m$ to $0$, so $d(m,0)=(\varphi^1_m-\varphi^1_0)+(\varphi^2_m-\varphi^2_0)$. A bus without injection sits at a weighted average of its neighbours' voltages, so no voltage lies outside the range set by the injection and withdrawal buses. Hence $\varphi^1_0\ge\varphi^1_k$ and $\varphi^2_m\le\varphi^2_k$, which gives $d(m,0)\le d(m,k)+d(k,0)$.} gives
\begin{equation}
  \begin{aligned}
  Z_{mm}(\bm{y}) &\le d_{\bm{y}}(m,k) + d_{\bm{y}}(k,0)\\
  &= d_{\bm{y}}(m,k) + Z_{kk}(\bm{y}) \le d_{\bm{y}}(m,k) + 1/r_k ,
  \end{aligned}
  \label{eq:tri}
\end{equation}
where the last step follows from the compliance of $\bm{y}$ at SSN $k$, \mbox{$F_k(\bm{y})=S_\mathrm{b}/Z_{kk}(\bm{y})\ge R_k$}, that is, $Z_{kk}(\bm{y})\le1/r_k$. The effective reactance can be written as $d(a,b)=\max_{\bm{v}}\{2(v_a-v_b)-\bm{v}^{\top}\bm{L}\bm{v}\}$. Here $\bm{v}$ is any vector of node voltages (pu), $v_a$ and $v_b$ are its entries at nodes $a$ and $b$, and $\bm{L}$ is the nodal susceptance matrix of the network considered, a Laplacian with $\sum_j 1/x_{ij}$ on the diagonal and $-1/x_{ij}$ for each branch $ij$. For the branch network $\bm{L}=\bm{B}$, and for the augmented network it also contains node $0$ and the source branches. Adding branches can only increase $\bm{v}^{\top}\bm{L}\bm{v}$, so $d_{\bm{y}}(m,k)\le d(m,k)$.\footnote{Physically, $d(a,b)$ is the voltage needed to drive a unit current from $a$ to $b$. A new branch gives that current an extra route, so it needs less voltage, never more.} In the EM case, the EM is the only path to node $0$, so $Z^{\mathrm{EM}}_{mm}=1/r_k+d(k,m)$. Hence $Z_{mm}(\bm{y})\le Z^{\mathrm{EM}}_{mm}$ and $F_m(\bm{y})\ge F^{\mathrm{EM}}_m$. \hfill$\square$

\subsection{Proof of the remark in \texorpdfstring{\cref{sec:n1}}{Section III-D}}\label[appsec]{app:prop3}
The idea is simple: the unit loss lowers the SSN fault level less in a compliant configuration $\bm{y}$ than in the EM case, and $\bm{y}$ does not start any lower. If $S_k=0$, the EM case has only the must-run SSRs, which every compliant $\bm{y}$ also has, so the result follows from \cref{eq:mono}. Otherwise $F^{\mathrm{EM}}_k=R_k$, and the proof takes three steps.

\emph{Step 1: size of the drop.} Hold bus $k$ at \SI{1}{pu}, with every source as its reactance to ground, and let $p_j$ be the voltage at bus $j$, as in \cref{app:convex}. By \cref{eq:mono}, a source at bus $j$ raises $F_k$ at the rate $S_\mathrm{b}p_j^2$ per pu of admittance. Removing a unit $\Delta y$ at bus $i$ gradually therefore lowers $F_k$ by
\[
  \begin{aligned}
  \Delta F_k(\bm{y}) &= F_k(\bm{y})-F_k(\bm{y}-\Delta y\,\bm{e}_i)\\
  &= S_\mathrm{b}\textstyle\int_0^1 \Delta y\; p_i^2\big(\bm{y}-t\,\Delta y\,\bm{e}_i\big)\,\mathrm{d}t .
  \end{aligned}
\]
Here $\bm{y}-t\,\Delta y\,\bm{e}_i$ is the vector $\bm{y}$ with only its entry at bus $i$ reduced by $t\,\Delta y$, and $p_i(\cdot)$ is the voltage of Step 1 for these sources. As $t$ runs from 0 to 1, the unit goes from fully online to lost, and the integral adds up the rate $S_\mathrm{b}p_i^2$ over this removal.

\emph{Step 2: more sources elsewhere, smaller drop.} A source at bus $k$ is in parallel with the voltage that holds bus $k$, so it changes no $p_j$, and $p_k=1$. A source at another bus pulls the voltages towards zero, since each bus without injection sits at a weighted average of its neighbours' voltages and the zero voltage behind its source. So $p_j$ can only fall as sources are added away from bus $k$.

\emph{Step 3: comparison.} With one SSN, the EM case has only the must-run SSRs away from bus $k$, and every compliant $\bm{y}$ has at least these, also while the unit is removed. By Step 2, $p_i$ is no larger in $\bm{y}$ than in the EM case, so by Step 1 the drop is no larger either, and equal if $i=k$. As $F_k(\bm{y})\ge R_k=F^{\mathrm{EM}}_k$ before the loss, $\bm{y}$ stays at or above the EM case after it. \hfill$\square$

\subsection{Assumed physical fleets}\label[appsec]{app:fleet}
The table lists the synchronous stations assumed in each test system. $S^{\mathrm{u}}$ is the short-circuit power of one unit.

\begin{center}\linespread{1}\scriptsize\setlength{\tabcolsep}{2.5pt}
\begin{adjustbox}{max width=\columnwidth}\begin{tabular}{@{}llrrr@{\hspace{2em}}llrrr@{}}
\toprule
System & Station & Bus & Units & $S^{\mathrm{u}}$ (MVA) & System & Station & Bus & Units & $S^{\mathrm{u}}$ (MVA) \\
\cmidrule(r{1em}){1-5}\cmidrule(l){6-10}
PJM-5 & Alta & A & 1 & 650 & IEEE-118 & SG49 & 49 & 2 & 895 \\
 & Park City & A & 1 & 600 &  & SG65 & 65 & 2 & 1,445 \\
 & Solitude & C & 2 & 1,500 &  & SG66 & 66 & 2 & 1,445 \\
 & Sundance & D & 1 & 1,200 &  & SG69 & 69 & 2 & 2,370 \\
 & Brighton & E & 2 & 1,800 &  & SG80 & 80 & 2 & 1,695 \\
IEEE-118 & SG10 & 10 & 2 & 1,620 &  & SG89 & 89 & 2 & 2,080 \\
 & SG25 & 25 & 2 & 940 &  & SG100 & 100 & 2 & 1,035 \\
 & SG26 & 26 & 2 & 1,220 &  & & & & \\
\bottomrule
\end{tabular}
\end{adjustbox}
\end{center}

\subsection{EMs sized for system-normal and \texorpdfstring{$N{-}1$}{N-1} requirements}
\begin{figure}[t]
  \centering
  \begin{tikzpicture}[font=\scriptsize, node distance=6mm,
      box/.style={draw, rounded corners=1pt, align=center, text width=0.25\columnwidth, inner sep=2.5pt, minimum height=9mm},
      >={Stealth[length=1.5mm]}]
    \node[box] (a) {Size the EMs (rule $\RuleM$, with the contingencies in $\mathcal{A}$)};
    \node[box, right=of a] (b) {Check every contingency in $\mathcal{L}$};
    \node[box, right=of b] (c) {All $N{-}1$ requirements met: EM sizes};
    \draw[->] (a) -- (b);
    \draw[->] (b) -- node[above] {yes} (c);
    \draw[->] (b.south) -- ++(0,-4mm) -| node[pos=0.25, below] {no: add the worst violated contingencies to $\mathcal{A}$} (a.south);
  \end{tikzpicture}
  \caption{Rule $\RuleMC$: high-level illustration of the EM sizing for system-normal and $N{-}1$ requirements.}
  \label{fig:n1flow}
\end{figure}
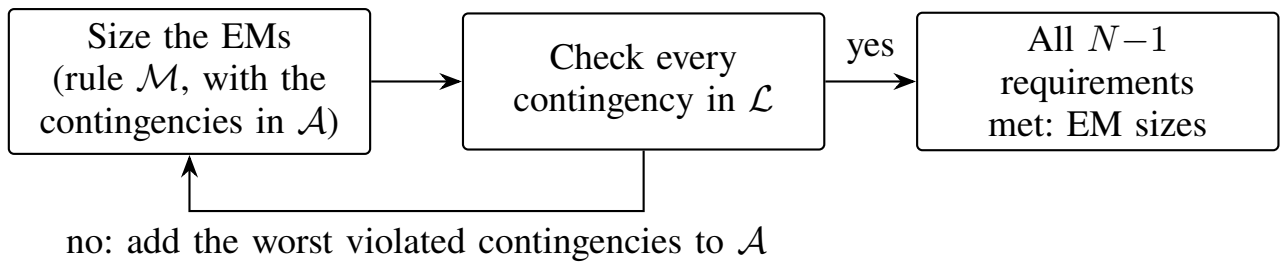

\label[appsec]{app:n1sizing}
This preliminary study sizes the EMs for both system-normal and $N{-}1$ requirements, for IEEE-118 S1. The contingencies $\mathcal{L}$ are those of \cref{sec:n1} (\AppNCont{} in all), and the $N{-}1$ requirement $R^{N-1}_{k\ell}$ is the fault level of the reference dispatch at SSN $k$ under contingency $\ell$.\footnote{In a real system, a single $N{-}1$ requirement may be given for each SSN instead.} Rule $\RuleMC$ adds these requirements to rule $\RuleM$ in \cref{eq:min}:
\begin{equation}
  \begin{aligned}
  (\RuleMC)\quad & \textstyle\min_{\bm{S}\ge\bm{0}}\ \sum_{k}S_k \ \text{ s.t. } F^{\mathrm{EM}}_k(\bm{S})\ge R_k,\\
  & F^{\mathrm{EM}}_k(\bm{S};\ell)\ge R^{N-1}_{k\ell},\ k\in\mathcal{K},\ \ell\in\mathcal{L},
  \end{aligned}
  \label{eq:minc}
\end{equation}
where $F^{\mathrm{EM}}_k(\bm{S};\ell)$ is the fault level at SSN $k$ under contingency $\ell$. By \cref{app:convex}, which holds for any network, the problem remains convex. It is solved by constraint generation (\cref{fig:n1flow}): the EMs are sized, checked under every contingency, and the worst violated contingency of each SSN is added, until none remains.

\begin{table}[t]
  \centering
  \caption{IEEE-118 S1: EMs sized for $N$, or for $N$ and $N{-}1$}
  \label{tab:n1sizing}
  \linespread{1}\scriptsize\setlength{\tabcolsep}{2.5pt}
  \begin{adjustbox}{max width=\columnwidth}\begin{tabular}{@{}llrrrrrr@{\hspace{8pt}}r@{}}
\toprule
Sized for & Network & EM total & \multicolumn{2}{c}{Number} & \multicolumn{3}{c}{$\rho_m$, non-SSN buses} & SSNs \\
\cmidrule(lr){4-5}\cmidrule(lr){6-8}\cmidrule(l){9-9}
 & & (MVA) & CD & MD & Min & Med. & Max & Min--max \\
\midrule
$N$ & Intact & 478 & 3,576 & 34 & 1.01 & 1.21 & 2.17 & 1.00--1.00 \\
\arrayrulecolor{black!20}\cmidrule[0.4pt]{2-9}\arrayrulecolor{black}
 & $N{-}1$ &  &  &  & 0.85 & 1.13 & 2.96 & 0.72--0.91 \\
\midrule
$N$ and $N{-}1$ & Intact & 830 & 1,633 & 43 & 1.02 & 1.21 & 2.73 & 0.88--0.92 \\
\arrayrulecolor{black!20}\cmidrule[0.4pt]{2-9}\arrayrulecolor{black}
 & $N{-}1$ &  &  &  & 0.77 & 1.13 & 2.68 & 0.58--0.77 \\
\bottomrule
\end{tabular}
\end{adjustbox}
\end{table}

The EMs sized for system-normal conditions fall short in \AppViolN{} of the \AppPairs{} pairs of SSN and contingency. Sizing them also for $N{-}1$ raises the total EM size by \AppTotalPct\%, from \AppTotalN{} to \AppTotal{}~MVA, and reduces the compliant dispatches from \AppNFeasN{} to \AppNFeas{} (\cref{tab:n1sizing}). At the SSNs, the EM case tended to give more strength than the weakest compliant dispatch, except under system-normal conditions with the EMs sized for $N$, where the EM case in S1 meets $R_k$ exactly and the ratio is 1.00. With the network intact, the EM case stays conservative at every non-SSN bus, with $\rho_m\ge\AppRhoMin$, while the larger EMs lift the SSNs above $R_k$, so some compliant dispatches give them slightly less, with ratios of \AppSsnMin--\AppSsnMax. Under $N{-}1$, the EM case may still be optimistic at \AppNOneBelow{} non-SSN buses, down to \AppNOneRhoMin, and at the SSNs, down to \AppNOneSsnMin. This lies outside the remark in \cref{sec:n1}, which assumes one SSN and an EM sized for system-normal conditions, so that $F^{\mathrm{EM}}_k=R_k$. Here the EMs already lift the SSNs above $R_k$ with the network intact, and the contingencies also include branch outages. Sizing for $N{-}1$ thus raises the EM sizes but may not remove the optimism under $N{-}1$ conditions.

\bibliographystyle{IEEEtran}
\bibliography{refs/references}

\end{document}